\documentclass[11pt]{article}

\usepackage[T1]{fontenc}
\usepackage[utf8]{inputenc}
\usepackage{lmodern}
\usepackage{amsmath,amssymb,amsthm,mathtools}
\usepackage{geometry}
\usepackage{graphicx}
\usepackage{enumitem}
\usepackage[colorlinks=true, linkcolor=blue, citecolor=blue, urlcolor=blue]{hyperref}
\numberwithin{equation}{section}
\newtheorem{theorem}{Theorem}[section]
\newtheorem{lemma}[theorem]{Lemma}
\newtheorem{proposition}[theorem]{Proposition}
\newtheorem{corollary}[theorem]{Corollary}
\theoremstyle{definition}

\theoremstyle{remark}

\newtheorem*{remark*}{Remark}

\newcommand{\ddc}{dd^{c}}

\newcommand{\LR}{L_{\mathbb R}}
\newcommand{\HBC}{H^{1,1}_{\mathrm{BC}}}

\title{Weight-Degree Positivity for Strict Locally Conformally K\"ahler Manifolds\\[0.4em]
{\large Conformal volume and pseudoeffectivity of the weight class}}
\author{Chen Pan\thanks{School of Mathematics, Sichuan University, Chengdu, China.
E-mail: \texttt{2026322010031@stu.scu.edu.cn}}
\and Li Sheng\thanks{Corresponding author. School of Mathematics, Sichuan University, Chengdu, China. E-mail: \texttt{lsheng@scu.edu.cn}.}
\and Honghaojie You\thanks{School of Mathematics, Sichuan University, Chengdu, China.
E-mail: \texttt{2021222010029@stu.scu.edu.cn}}}
\date{}

\hypersetup{
pdftitle={Weight-Degree Positivity for Strict Locally Conformally Kahler Manifolds},
pdfauthor={Chen Pan, Li Sheng, and Honghaojie You},
pdfkeywords={locally conformally Kahler manifold, weight bundle, Gauduchon metric, positive current, conformal volume, pseudoeffectivity}
}
\begin{document}
\maketitle
\begin{abstract}
Let \(M\) be a compact connected complex manifold of complex dimension \(n\ge2\), carrying a locally conformally K\"ahler structure \((\omega,\theta)\), and let \(L\) be the complex weight bundle. For every Gauduchon metric \(\eta\) on \(M\) the degree \(\deg_\eta L=\int_M\Theta\wedge\eta^{n-1}\), with \(\Theta=d^c\theta\), is nonnegative; it is positive whenever \([\theta]\neq0\), while an exact \(\theta\) makes all these degrees vanish. This settles Question~47.18 of Ornea and Verbitsky \cite{OVbook} and their Conjecture~4.14 \cite{Ornea25a}. We combine an exact conformal volume identity with a minimum-eigenvalue equation to rule out a negative degree. As an application, the Bott--Chern class of the weight bundle is pseudoeffective on every compact LCK manifold --- this is Conjecture~5.13 of \cite{Ornea25b} --- and in the strict case it contains a nonzero positive exact \((1,1)\)-current, so no strongly Gauduchon metric exists.
\end{abstract}
\vspace{0.4em}
\par\vspace{0.3em}

\section{Introduction}
\label{sec:intro}
Let \(M\) be a compact connected complex manifold of complex dimension \(n\ge2\). A locally conformally K\"ahler (LCK) structure is a Hermitian form \(\omega\) together with a closed real one-form \(\theta\), the Lee form, subject to \(d\omega=\theta\wedge\omega\). Locally, where \(\theta=df\), the form \(e^{-f}\omega\) is K\"ahler. Strictness means \([\theta]\neq0\) in \(H^1(M,\mathbb R)\).

Let \(L\) be the complex weight bundle, with flat connection \(d-\theta\) and holomorphic structure \(\bar\partial_L=\bar\partial-\theta^{0,1}\). Throughout, \(d^c=i(\bar\partial-\partial)\) and \(\theta^c=-\theta\circ J\). Take the metric in which the smooth weight frame has unit length; the real Chern curvature is then \(\Theta=d^c\theta=-d\theta^c\). As a real two-form \(\Theta\) is exact, although its ordinary Bott--Chern class can be nonzero. The twisted Bott--Chern class of the LCK form itself is treated in \cite{Ornea09}. For a Gauduchon metric \(\eta\) one has \(\ddc\eta^{n-1}=0\), so the degree pairing sees only \([\Theta]_{BC}\). We suppress the factor \(1/(2\pi)\) in this pairing.

For a compact strict LCK manifold, Ornea and Verbitsky asked whether the weight bundle has positive degree with respect to every Gauduchon metric \cite[Question~47.18]{OVbook}:
\[
\deg_\eta L=\int_M\Theta_L\wedge\eta^{n-1}>0
\qquad\text{for every Gauduchon metric }\eta,
\]
which Conjecture~4.14 of the preprint version of \cite{Ornea25a} restates for the Lee class:
\[
\deg_\eta[\theta]=\int_Md^c\theta\wedge\eta^{n-1}>0.
\]
Both formulations are one positivity problem: with our convention for \(L\), \(\Theta_L=d^c\theta\). An exact Lee form gives degree zero, so the case of interest is \([\theta]\neq0\). Under the convention \(d-\theta\), the answer to both questions is the following.

\begin{theorem}[Weight-degree positivity]
\label{thm:main}
For every Gauduchon metric \(\eta\) on \(M\),
\[
\deg_\eta L=\int_M\Theta\wedge\eta^{n-1}\ge0.
\]
If \([\theta]\neq0\), then \(\deg_\eta L>0\) for every \(\eta\). If \(\theta\) is exact, then \(\deg_\eta L=0\) for every \(\eta\).
\end{theorem}

Each Hermitian conformal class contains a Gauduchon representative, unique up to scale \cite{Gauduchon77,Gauduchon84}. For the representative \(\omega_g\) of the given LCK class, the degree formula \eqref{eq:deg-omega-g} gives positivity in the strict case; this is Remark~4.15 of \cite{Ornea25a}. What remains is to control the degree for \(\eta\) in every other conformal class. On a non-K\"ahler compact complex surface the de Rham exact Bott--Chern classes of bidegree \((1,1)\) form a real line, and its positive orientation is the same for every Gauduchon metric \cite[Remark~2.4]{Teleman06}. So on a strict LCK surface positivity for \(\omega_g\) already forces positivity for every \(\eta\). In higher dimension, Theorem~4.17 of \cite{Ornea25a} proves positivity for \(n>3\) when \(M\) is bimeromorphic to an LCK manifold with potential, an Oeljeklaus--Toma manifold, or a Kato manifold. The numbering of arXiv:2407.04623v2 is used here and above. Theorem~\ref{thm:main} needs no bimeromorphic hypothesis and applies in all dimensions \(n\ge2\).

The Vaisman case has additional structure. For compact Vaisman manifolds, the Sasakian mapping-torus description is understood up to diffeomorphism \cite{Bazzoni16,Ornea03}, and the Bott--Chern cohomology can be computed using the transverse K\"ahler structure \cite{Istrati23}. LCK manifolds with potential and their topology are studied in \cite{Ornea10,Ornea10b}. For compact LCK manifolds of algebraic dimension \(n-1\), see \cite{Ornea26}.

Our proof starts from a volume calculation. The Pome notes \cite[Proposition~23.2.14]{Pome} give the volume derivative. When the least eigenvalue of the weight curvature relative to the LCK form is constant, \cite[Theorem~23.2.15]{Pome} uses this derivative to obtain semipositivity. To treat a variable least eigenvalue, we solve a global equation. Suppose that \(\deg_\eta L<0\). The Gauduchon trace equation gives a smooth \(f\) such that \(\Theta+\ddc f\) has constant negative \(\eta\)-trace. This reduction also occurs in Yang's work \cite{Yang19}. The form \(\Theta+\ddc f\) therefore has a negative eigenvalue at each point, also with respect to \(e^{-f}\omega\).

Theorem~\ref{thm:min-eigen}, applied with the Hermitian form \(e^{-f}\omega\), gives a continuous \(u\) for which \(u+f\) is quasi-plurisubharmonic and
\[
\lambda_{\min,e^{-f}\omega}\bigl(\Theta+\ddc(f+u)+e^{-(f+u)}\omega\bigr)=0
\]
in the viscosity sense; since \(u\) is bounded and \(f\) is smooth, \(u\) is quasi-plurisubharmonic as well. For the corresponding first-eigenvalue Dirichlet problem on bounded domains, see \cite{Abja23} and \cite{HL19}. We prove that \(e^{-(f+u)}\omega+\Theta+\ddc(f+u)\) is positive as a current and that its top power vanishes as a measure. The background \(e^{-(f+u)}\omega\) is only continuous and need not be closed. We identify the measure locally using the Dirichlet problem and Bedford--Taylor products \cite{BT76,BedfordTaylor82,GuanLi10}. Approximation \cite{Blocki07} then gives
\[
0=\int_M\bigl(e^{-(f+u)}\omega+\Theta+\ddc(f+u)\bigr)^n
\ge\int_Me^{-n(f+u)}\omega^n>0.
\]
Thus every degree is nonnegative.

 In the strict case, \(\deg_{\omega_g}L>0\). For small \(t>0\), the form \(\eta^{n-1}-t\omega_g^{n-1}\) is the \((n-1)\)-st power of a Gauduchon metric. Indeed, by \cite[proof of Theorem~4.7, pp.~279--280, (4.8)--(4.11)]{Michelsohn82}, the \((n-1)\)-st power map carries the cone of strictly positive \((1,1)\)-forms bijectively onto the cone of strictly positive \((n-1,n-1)\)-forms; hence \(\eta^{n-1}-t\omega_g^{n-1}=\eta_t^{n-1}\) for a unique positive \(\eta_t\), and \(\ddc\eta_t^{n-1}=0\) because the given form is \(\ddc\)-closed. Pairing with \(\Theta\) gives \(\deg_\eta L\ge t\deg_{\omega_g}L>0\). If \(\theta=dh\), then \(\Theta=-\ddc h\), so every degree vanishes by integration by parts.

Integrating the volume derivative gives an exact mixed volume identity. If \(\omega+\Theta\ge0\), we obtain
\begin{equation}
\label{eq:volume-identity}
\int_M(\omega+\Theta)^n-\int_M\omega^n
=
n\sum_{k=0}^{n-2}\int_M\theta\wedge\theta^c\wedge\omega^{n-1-k}\wedge(\omega+\Theta)^k.
\end{equation}
The terms on the right are nonnegative. As an application of Theorem~\ref{thm:main}, we prove the pseudoeffectivity of the weight class on every compact LCK manifold, as conjectured by Ornea and Verbitsky \cite[Conjecture~5.13]{Ornea25b}. Section~\ref{sec:prelim} gives the preliminaries, and Section~\ref{sec:main} proves Theorem~\ref{thm:main} and the application.

\section{Preliminaries}
\label{sec:prelim}
All manifolds below are connected, compact and without boundary unless a domain is specified, and all Hermitian and Lee forms are smooth. For a real one-form \(\alpha\) we use the conventions
\begin{equation}
\label{eq:dc-def}
d^c=i(\bar\partial-\partial),
\quad
dd^c=2i\partial\bar\partial,
\quad
\alpha^c=-\alpha\circ J.
\end{equation}
Thus \(d^cf=(df)^c\), and
\begin{equation}
\label{eq:d-dc-closed}
d\alpha=0
\quad\Longrightarrow\quad
d^c\alpha=-d\alpha^c.
\end{equation}
The real weight line bundle is the bundle \(\LR\) associated with the character \(\operatorname{GL}(2n,\mathbb R)\ni A\mapsto|\det A|^{1/n}\), in the convention of \cite[Section~2.1]{Ornea09}. An LCK metric gives a smooth global trivialization of \(\LR\). In this trivialization the flat connection reads \(D=d-\theta\), and the complex weight bundle is \(L=\LR\otimes_{\mathbb R}\mathbb C\). We identify \(L\) smoothly with \(M\times\mathbb C\) and give it the holomorphic structure
\[
\bar\partial_L=D^{0,1}=\bar\partial-\theta^{0,1}.
\]
Since \(D^2=-d\theta=0\) and \(\bar\partial_L^2=-\bar\partial\theta^{0,1}=0\), the result is a flat holomorphic line bundle. The same flat structure appears as the positive real holonomy character \(\gamma\mapsto\exp(\int_\gamma\theta)\), viewed as a character with values in \(\mathbb C^*\), again in the convention of \cite{Ornea09}. Fix the Hermitian metric \(h\) in which the global smooth frame \(e\) of \(M\times\mathbb C\) has unit length, and pick local primitives \(\theta=df_i\) over a cover \(\{U_i\}\). Then
\[
s_i=e^{f_i}e,
\quad
Ds_i=0,
\quad
s_i=e^{f_i-f_j}s_j,
\quad
h(s_i,s_i)=e^{2f_i},
\]
so the transition functions are locally constant and positive real. The flat connection \(D\) need not preserve \(h\): in the unit frame \(e\) one has \(De=-\theta e\), so \(D\) preserves \(h\) exactly when \(\theta=0\), and only then does \(D\) coincide with the Chern connection of \((L,h)\). Let \(F_h\) be the curvature of that connection. Then
\[
iF_h=-i\partial\bar\partial\log h(s_i,s_i)
=
-2i\partial\bar\partial f_i
=
-\ddc f_i
=
d^c\theta
=
-d\theta^c
=
\Theta.
\]
So \(\Theta/(2\pi)\) represents the usual first Chern class. Writing the same Lee form as \(d+\theta\), following \cite[Definition~1.9]{Ornea10b}, gives the dual bundle \(L^*\); with the dual metric,
\[
-i\partial\bar\partial\log(e^{-2f_i})=\ddc f_i=-\Theta,
\quad
\deg_\eta L^*=-\deg_\eta L.
\]
A Hermitian form \(\eta\) carries the Riemannian metric \(g_\eta(X,Y)=\eta(X,JY)\), and pointwise norms are taken with respect to it. Volumes are integrated against \(\eta^n\), with the factor \(1/n!\) suppressed.

\begin{lemma}[Pointwise identities]
\label{lem:pointwise}
Let \(\alpha\) be a real one-form and \(H\) a real \((1,1)\)-form. Then
\begin{equation}
\label{eq:pointwise}
\alpha\wedge\alpha^c\wedge\eta^{n-1}=\frac{|\alpha|^2_\eta}{n}\eta^n,
\quad
H\wedge\eta^{n-1}=\frac{\Lambda_\eta H}{n}\eta^n,
\end{equation}
and \(\alpha\wedge\alpha^c\ge0\).
\end{lemma}

\begin{proof}
At a point, choose a real orthonormal coframe \(e^j,f^j\) with
\[
\eta=\sum_{j=1}^n e^j\wedge f^j,
\quad
\alpha=re^1,
\quad
\alpha^c=rf^1.
\]
Then
\[
\alpha\wedge\alpha^c\wedge\eta^{n-1}
=
r^2(n-1)!e^1\wedge f^1\wedge\cdots\wedge e^n\wedge f^n
=
\frac{r^2}{n}\eta^n.
\]
Choosing next a unitary frame in which \(H=\sum_{j=1}^n h_je^j\wedge f^j\) gives
\[
H\wedge\eta^{n-1}=\frac{h_1+\cdots+h_n}{n}\eta^n=\frac{\Lambda_\eta H}{n}\eta^n.
\]
For the sign,
\[
(\alpha\wedge\alpha^c)(X,JX)=\alpha(X)^2+\alpha(JX)^2\ge0.
\]
\end{proof}

Let \(\eta\) be a Gauduchon metric and \(f\in C^\infty(M,\mathbb R)\). Integration by parts gives
\begin{equation}
\label{eq:Gauduchon-condition}
\int_M \ddc f\wedge\eta^{n-1}
=
\int_M f\,\ddc\eta^{n-1}
=
0.
\end{equation}
The real Bott--Chern group in bidegree \((1,1)\) is
\[
\HBC(M,\mathbb R)=\frac{\{\alpha\in A^{1,1}(M,\mathbb R):d\alpha=0\}}{\{\ddc f:f\in C^\infty(M,\mathbb R)\}}.
\]
For another representative \(\Theta+\ddc f\) of \([\Theta]_{BC}\),
\[
\int_M(\Theta+\ddc f)\wedge\eta^{n-1}-\int_M\Theta\wedge\eta^{n-1}
=\int_M\ddc f\wedge\eta^{n-1}=\int_M f\,\ddc\eta^{n-1}=0.
\]
Hence \(\deg_\eta L=\int_M\Theta\wedge\eta^{n-1}\) depends only on \([\Theta]_{BC}\); the fixed positive factor \(1/(2\pi)\) carried by the usual first Chern form is suppressed. Independence of the metric also has a direct proof. For the Hermitian metric \(e^{-\varphi}h\),
\[
iF_{e^{-\varphi}h}-iF_h=i\partial\bar\partial\varphi=\tfrac12\ddc\varphi,
\quad
\int_M(iF_{e^{-\varphi}h}-iF_h)\wedge\eta^{n-1}=0.
\]

\begin{equation}
\label{eq:conformal-change}
d(e^{-u}\omega)=e^{-u}(d\omega-du\wedge\omega)=(\theta-du)\wedge e^{-u}\omega,
\quad
d^c(\theta-du)=\Theta+\ddc u.
\end{equation}
For a continuous quasi-plurisubharmonic \(u\), the products of the current
\begin{equation}
\label{eq:current}
e^{-u}\omega+\Theta+\ddc u
\end{equation}
are defined below.

\begin{lemma}[Gauduchon representative]
\label{lem:gauduchon-lee}
Let \(\omega_g=e^{-f_g}\omega\) be the Gauduchon representative of the class of \(\omega\), with Lee form \(\theta_g=\theta-df_g\). Then
\begin{equation}
\label{eq:deg-omega-g}
\deg_{\omega_g}L
=
(n-1)\int_M\theta_g\wedge\theta_g^c\wedge\omega_g^{n-1}
=
\frac{n-1}{n}\int_M|\theta_g|^2_{\omega_g}\omega_g^n.
\end{equation}
In particular, \([\theta]\neq0\) implies \(\deg_{\omega_g}L>0\).
\end{lemma}

\begin{proof}
By \eqref{eq:Gauduchon-condition},
\[
\int_M\Theta\wedge\omega_g^{n-1}=\int_M(\Theta+\ddc f_g)\wedge\omega_g^{n-1}.
\]
The Lee form \(\theta_g\) satisfies \(d\theta_g^c=-(\Theta+\ddc f_g)\), and from \(d\omega_g=\theta_g\wedge\omega_g\) one obtains \(d(\omega_g^{n-1})=(n-1)\theta_g\wedge\omega_g^{n-1}\). Thus
\[
 d\theta_g^c=-(\Theta+\ddc f_g),
 \quad
 d(\omega_g^{n-1})=(n-1)\theta_g\wedge\omega_g^{n-1},
\]
and Stokes' theorem gives
\begin{align*}
0
&=\int_M d\bigl(\theta_g^c\wedge\omega_g^{n-1}\bigr)\\
&=
-\int_M(\Theta+\ddc f_g)\wedge\omega_g^{n-1}
-
(n-1)\int_M\theta_g^c\wedge\theta_g\wedge\omega_g^{n-1}\\
&=
-\deg_{\omega_g}L+(n-1)\int_M\theta_g\wedge\theta_g^c\wedge\omega_g^{n-1}.
\end{align*}
Applying \eqref{eq:pointwise} to the last integral yields \eqref{eq:deg-omega-g}. If \(\deg_{\omega_g}L=0\), the continuous nonnegative function \(|\theta_g|^2_{\omega_g}\) has zero integral, so \(\theta_g=0\) and \(\theta=df_g\).
\end{proof}

Fix a ball \(B\Subset\mathbb C^n\) and take the Euclidean K\"ahler form \(\kappa=\ddc|z|^2\). Given a continuous quasi-plurisubharmonic \(v\), some constant \(C>0\) makes \(v+C|z|^2\) plurisubharmonic on a smaller ball: a local lower bound for \(\ddc v\) can always be raised to a positive constant. For a continuous real \((1,1)\)-form \(\beta\), the power \((\beta+\ddc v)^n\) is defined locally by the expansion
\begin{equation}
\label{eq:binomial}
(\beta+\ddc v)^n
=
\sum_{q=0}^n\binom{n}{q}
(\beta-C\kappa)^{n-q}\wedge\bigl(\ddc(v+C|z|^2)\bigr)^q.
\end{equation}
The Bedford--Taylor currents \((\ddc(v+C|z|^2))^q\) have measure coefficients \cite{BedfordTaylor82}; each term in \eqref{eq:binomial} thus defines a measure of top degree. For \eqref{eq:binomial}, independence of \(C\) and compatibility on overlaps of charts follow from the binomial formula for smooth regularizations together with locally uniform limits.

\begin{lemma}[Stability of mixed products]
\label{lem:convergence}
Let \(v_j,v\) be continuous quasi-plurisubharmonic functions and \(\beta_j,\beta\) continuous real \((1,1)\)-forms. Assume that \(\beta_j\to\beta\) and \(v_j\to v\) locally uniformly, and that \(\ddc v_j\ge-C\kappa\) locally with \(C>0\) independent of \(j\). Then \((\beta_j+\ddc v_j)^n\) converges weakly to \((\beta+\ddc v)^n\), that is,
\begin{equation}
\label{eq:convergence}
\lim_{j\to\infty}\int\psi\,(\beta_j+\ddc v_j)^n=\int\psi\,(\beta+\ddc v)^n
\end{equation}
for every continuous compactly supported test function \(\psi\). If \(\beta+\ddc v\ge0\), then \((\beta+\ddc v)^n\) is a nonnegative measure.
\end{lemma}

\begin{proof}
On every ball \(B_0\) relatively compact in the ball \(B\Subset\mathbb C^n\), choose \(C>0\) with \(\ddc v_j\ge-C\kappa\) for all \(j\). Since \(v_j\to v\) locally uniformly, \(\ddc v_j\to\ddc v\) in distributions, so \(\ddc v\ge-C\kappa\) on \(B_0\). Thus \(v_j+C|z|^2\) and \(v+C|z|^2\) are plurisubharmonic there. By \cite[Proposition~2.3]{BT76}, for \(0\le q\le n\),
\[
\bigl(\ddc(v_j+C|z|^2)\bigr)^q
\longrightarrow
\bigl(\ddc(v+C|z|^2)\bigr)^q
\quad\text{weakly on }B_0.
\]
Let \(K\Subset B'\Subset B_0\). The Chern--Levine--Nirenberg estimate \cite{CLN69} gives
\[
\int_K\bigl(\ddc(v_j+C|z|^2)\bigr)^q\wedge\kappa^{n-q}
\le
C_{K,B'}\bigl(1+\|v_j+C|z|^2\|_{L^\infty(B')}\bigr)^q,
\]
so the masses are bounded uniformly in \(j\). For every continuous test function \(\psi\) supported in \(K\), positivity of the Hessian powers gives
\[
\begin{aligned}
&\left|\int\psi\,\bigl((\beta_j-C\kappa)^{n-q}-(\beta-C\kappa)^{n-q}\bigr)
\wedge\bigl(\ddc(v_j+C|z|^2)\bigr)^q\right|\\
&\qquad\le
C_K\|\psi\|_\infty
\bigl\|(\beta_j-C\kappa)^{n-q}-(\beta-C\kappa)^{n-q}\bigr\|_{C(K)}
\int_K\bigl(\ddc(v_j+C|z|^2)\bigr)^q\wedge\kappa^{n-q}.
\end{aligned}
\]
The constant \(C_K\) does not depend on \(j\). Uniform convergence of \(\beta_j\) on \(K\) sends the coefficient norm to zero. Because the mass bound persists on a compact neighborhood of \(K\), the form \(\psi(\beta-C\kappa)^{n-q}\) can be approximated uniformly there by smooth test forms. Weak convergence therefore also gives \cite[Proposition~2.2]{BT76}
\[
\lim_{j\to\infty}\int\psi\,(\beta-C\kappa)^{n-q}
\wedge\bigl(\ddc(v_j+C|z|^2)\bigr)^q
=
\int\psi\,(\beta-C\kappa)^{n-q}
\wedge\bigl(\ddc(v+C|z|^2)\bigr)^q.
\]
Combining the last two displays and summing over \(q\) in \eqref{eq:binomial} proves \eqref{eq:convergence}.

Assume now that \(\beta+\ddc v\ge0\). Convolution with a nonnegative mollifier \(\rho_\varepsilon\) on a smaller ball gives
\[
\beta*\rho_\varepsilon+\ddc(v*\rho_\varepsilon)=(\beta+\ddc v)*\rho_\varepsilon\ge0.
\]
Both \(\beta*\rho_\varepsilon\to\beta\) and \(v*\rho_\varepsilon\to v\) locally uniformly, and \(\ddc(v*\rho_\varepsilon)\ge-C\kappa\) there. Hence, for every nonnegative continuous compactly supported \(\psi\), \eqref{eq:convergence} yields
\[
\int\psi\,(\beta+\ddc v)^n
=
\lim_{\varepsilon\downarrow0}\int\psi\,\bigl(\beta*\rho_\varepsilon+\ddc(v*\rho_\varepsilon)\bigr)^n
\ge0.
\]
\end{proof}

\begin{lemma}[Prescribed top power]
\label{lem:Dirichlet}
Let \(B=\{|z|<R\}\), let \(\beta\) be a smooth real \((1,1)\)-form near \(\overline B\), let \(\varphi\in C^\infty(\partial B)\) and let \(\varepsilon>0\). Then some \(v\in C^\infty(\overline B)\) satisfies
\begin{equation}
\label{eq:Dirichlet}
\beta+\ddc v>0,
\quad
(\beta+\ddc v)^n=\varepsilon\kappa^n,
\quad
v|_{\partial B}=\varphi.
\end{equation}
\end{lemma}

\begin{proof}
Extend \(\varphi\) smoothly past \(\overline B\). For \(K>0\) large enough,
\[
\beta+\ddc\bigl(\varphi+K(|z|^2-R^2)\bigr)=\beta+\ddc\varphi+K\kappa>0,
\]
and
\[
\bigl(\beta+\ddc\varphi+K\kappa\bigr)^n\ge\varepsilon\kappa^n,
\quad
\bigl(\varphi+K(|z|^2-R^2)\bigr)\big|_{\partial B}=\varphi.
\]
We apply \cite[Theorem~1.1]{GuanLi10} with unknown function \(4v\), boundary value \(4\varphi\) and subsolution \(4(\varphi+K(|z|^2-R^2))\). Since
\[
\beta+\frac{i}{2}\partial\bar\partial(4v)=\beta+2i\partial\bar\partial v=\beta+\ddc v,
\]
the theorem applies to general smooth real background forms and yields \eqref{eq:Dirichlet}.
\end{proof}

\section{Main Results and Applications}
\label{sec:main}
\subsection{The exact conformal volume identity}
\label{sec:volume-identity}
The exact conformal volume identity is proved here, together with positivity of its first-order term.

\begin{theorem}[Exact conformal volume identity]
\label{thm:volume-identity}
Let \(c>0\) satisfy \(c\omega+\Theta\ge0\). Then
\begin{equation}
\label{eq:volume-identity-c}
\int_M(c\omega+\Theta)^n-c^n\int_M\omega^n
=
n\sum_{k=0}^{n-2}\int_M\theta\wedge\theta^c\wedge(c\omega)^{n-1-k}\wedge(c\omega+\Theta)^k,
\end{equation}
and consequently
\begin{equation}
\label{eq:volume-lower}
\int_M(c\omega+\Theta)^n
\ge
c^n\int_M\omega^n+c^{n-1}\int_M|\theta|^2_\omega\omega^n.
\end{equation}
The two volume integrals in \eqref{eq:volume-identity-c} coincide if and only if the chosen Lee form vanishes.
\end{theorem}

\begin{proof}
For \(0\le t\le1\) we have
\[
c\omega+t\Theta=(1-t)c\omega+t(c\omega+\Theta),
\]
so the form \(c\omega+t\Theta\) is positive for \(t<1\), nonnegative at \(t=1\). Also
\[
d(c\omega+t\Theta)=c\theta\wedge\omega,
\quad
d(c\omega+t\Theta)^{n-1}=(n-1)\theta\wedge c\omega\wedge(c\omega+t\Theta)^{n-2}.
\]
With \(d\theta^c=-\Theta\), Stokes' formula gives
\begin{align*}
0
&=\int_M d\bigl(\theta^c\wedge(c\omega+t\Theta)^{n-1}\bigr)\\
&=
-\int_M\Theta\wedge(c\omega+t\Theta)^{n-1}
+
(n-1)\int_M\theta\wedge\theta^c\wedge c\omega\wedge(c\omega+t\Theta)^{n-2}.
\end{align*}
Hence
\begin{equation}
\label{eq:volume-derivative}
\begin{aligned}
\frac{d}{dt}\int_M(c\omega+t\Theta)^n
&=
n\int_M\Theta\wedge(c\omega+t\Theta)^{n-1}\\
&=
n(n-1)\int_M\theta\wedge\theta^c\wedge c\omega\wedge(c\omega+t\Theta)^{n-2}\ge0.
\end{aligned}
\end{equation}
At \(c=1\) this recovers the volume derivative of \cite[Proposition~23.2.14]{Pome}. Both sides of \eqref{eq:volume-derivative} are polynomials in \(t\), so the identity extends to the endpoints. Next
\[
(c\omega+t\Theta)^{n-2}
=
\sum_{k=0}^{n-2}\binom{n-2}{k}
(1-t)^{n-2-k}t^k(c\omega)^{n-2-k}\wedge(c\omega+\Theta)^k,
\]
and
\[
\binom{n-2}{k}\int_0^1(1-t)^{n-2-k}t^k\,dt
=
\frac{(n-2)!}{k!(n-2-k)!}\cdot\frac{k!(n-2-k)!}{(n-1)!}
=
\frac{1}{n-1}.
\]
Integration of \eqref{eq:volume-derivative} from \(0\) to \(1\) yields \eqref{eq:volume-identity-c}, and every term is nonnegative. Keeping \(k=0\) and applying \eqref{eq:pointwise} gives
\begin{align*}
\int_M(c\omega+\Theta)^n-c^n\int_M\omega^n
&\ge
nc^{n-1}\int_M\theta\wedge\theta^c\wedge\omega^{n-1}\\
&=
c^{n-1}\int_M|\theta|^2_\omega\omega^n.
\end{align*}
If the volume difference vanishes, then \(|\theta|^2_\omega=0\), hence \(\theta=0\). Conversely \(\theta=0\) forces \(\Theta=0\), and the volume difference vanishes too.
\end{proof}

\begin{corollary}[Monotonicity of the volume polynomial]
\label{cor:monotone}
The function \(t\mapsto\int_M(c\omega+t\Theta)^n\) is nondecreasing on every interval of \(t\ge0\) on which \(c\omega+t\Theta>0\). When \([\theta]\neq0\) it is strictly increasing on that interval.
\end{corollary}

\begin{proof}
Start from \eqref{eq:volume-derivative}, the volume derivative of \cite[Proposition~23.2.14]{Pome}. If \([\theta]\neq0\), then \(\theta\) is not identically zero. Wherever \(\theta\neq0\), the form \(\theta\wedge\theta^c\) is semipositive and nonzero. Wedging it with \(c\omega\wedge(c\omega+t\Theta)^{n-2}\) makes the product strictly positive there, so the last integral in \eqref{eq:volume-derivative} is positive.
\end{proof}

Take \(n=2\). Then \eqref{eq:volume-identity-c} becomes
\begin{equation}
\label{eq:n2-identity}
\int_M(c\omega+\Theta)^2-c^2\int_M\omega^2
=
c\int_M|\theta|^2_\omega\omega^2,
\end{equation}
which holds for every \(c>0\), with no positivity assumption. Indeed,
\[
\int_M\Theta^2=-\int_M d(\theta^c\wedge\Theta)=0,
\]
hence
\begin{align*}
\int_M(c\omega+\Theta)^2-c^2\int_M\omega^2
&=
2c\int_M\Theta\wedge\omega\\
&=
2c\int_M\theta\wedge\theta^c\wedge\omega
=
c\int_M|\theta|^2_\omega\omega^2.
\end{align*}
In any dimension, the same polynomial computation gives the integral identity \eqref{eq:volume-identity-c} without any positivity assumption; and by \eqref{eq:conformal-change}, these formulas apply to every conformal LCK metric \(e^{-u}\omega\).

\subsection{The minimum-eigenvalue equation}
\label{sec:min-eigen}
We solve the minimum-eigenvalue equation on a compact manifold; positivity of the degree is deduced in the next subsection.

For a real \((1,1)\)-form \(H\), let \(\lambda_{\min,\omega}(H)\) be its minimum eigenvalue with respect to \(\omega\). A coordinate ball is a Euclidean ball in holomorphic coordinates whose closure lies in the chart, and \(\lambda_{\min,\kappa}(H)\) is the minimum eigenvalue with respect to \(\kappa=\ddc|z|^2\). The sign of the minimum eigenvalue is independent of the reference metric.

\begin{theorem}[Minimum-eigenvalue equation]
\label{thm:min-eigen}
Let \(\omega\) be a Hermitian form on a compact complex manifold and \(\chi\) a smooth real \((1,1)\)-form, with
\[
\lambda_{\min,\omega}(\chi)<0
\]
at every point. Then there exists a continuous quasi-plurisubharmonic function \(u\) with
\begin{equation}
\label{eq:min-eigen-solution}
\chi+\ddc u+e^{-u}\omega\ge0,
\quad
(\chi+\ddc u+e^{-u}\omega)^n=0.
\end{equation}
It is also the unique continuous viscosity solution of
\begin{equation}
\label{eq:min-eigen}
\lambda_{\min,\omega}(\chi+\ddc u)+e^{-u}=0.
\end{equation}
\end{theorem}

\begin{proof}
The proof has three parts: the comparison principle, the Perron construction, and the identification of the top power. By compactness, there are constants \(a<b\) such that
\[
\chi+e^{-a}\omega>0,
\quad
\lambda_{\min,\omega}(\chi+e^{-b}\omega)<0
\]
everywhere.

\emph{Part 1. Comparison principle.} In holomorphic coordinates the equation reads
\[
-\lambda_{\min,\kappa}(\chi_x+\ddc u+e^{-u}\omega_x)=0.
\]
For real \((1,1)\)-forms \(H\le K\) at \(x\) the Rayleigh quotient gives
\[
-\lambda_{\min,\kappa}(\chi_x+K+e^{-r}\omega_x)
\le
-\lambda_{\min,\kappa}(\chi_x+H+e^{-r}\omega_x).
\]
The operator is therefore degenerate elliptic. Fix a \(\kappa\)-unit direction \(\xi\); on \(h\), the second-order part of the negative Rayleigh quotient acts as
\[
-\ddc h(\xi,J\xi)=-\bigl(D^2h(\xi,\xi)+D^2h(J\xi,J\xi)\bigr),
\]
whose principal symbol is \(-(\zeta(\xi)^2+\zeta(J\xi)^2)\le0\). The whole operator is the supremum of these directional operators, and at a simple least Hermitian eigenvalue the principal symbol of the linearization comes from a minimizing direction. At contact with a \(C^2\) test function \(\varphi\), the second-order argument is \(\ddc\varphi(x)\). Take a closed coordinate ball with \(\omega\ge c_0\kappa\) for some \(c_0>0\). For \(a\le s\le r\le b\) this gives \((e^{-s}-e^{-r})\omega_x\ge c_0(e^{-s}-e^{-r})\kappa\). Minima over \(\kappa\)-unit vectors then yield
\begin{equation}
\label{eq:monotonicity}
\begin{aligned}
&\lambda_{\min,\kappa}(\chi_x+H+e^{-s}\omega_x)
-
\lambda_{\min,\kappa}(\chi_x+H+e^{-r}\omega_x)\\
&\qquad\ge
c_0(e^{-s}-e^{-r})
=
c_0\int_s^r e^{-t}\,dt
\ge
c_0e^{-b}(r-s).
\end{aligned}
\end{equation}
So the negative minimum-eigenvalue operator is strictly increasing in its scalar argument.

Suppose that \(\varphi\in C^2\) touches an upper semicontinuous subsolution \(v\) from above at \(x\), so that \(\varphi(x)=v(x)\) and \(\varphi\ge v\) near \(x\). Then
\[
\chi_x+\ddc\varphi(x)+e^{-v(x)}\omega_x\ge0.
\]
Should \(\varphi\) touch a lower semicontinuous supersolution \(w\) from below at \(y\), then
\[
\lambda_{\min,\kappa}\bigl(\chi_y+\ddc\varphi(y)+e^{-w(y)}\omega_y\bigr)\le0.
\]
Assume \(a\le v,w\le b\) and \(\max_M(v-w)>0\). Center holomorphic coordinates at a point where this maximum is attained, and take a closed ball \(\overline B_R(0)\) inside the chart. On this ball choose \(c_0\) as in \eqref{eq:monotonicity} and fix \(\delta>0\). For each \(\alpha>0\) the upper semicontinuous function
\[
v(x)-w(y)-\frac{\alpha}{2}|x-y|^2-\delta|x|^2
\]
reaches its maximum on \(\overline B_R(0)\times\overline B_R(0)\) at some \((x_\alpha,y_\alpha)\). Comparison with \((0,0)\) gives
\[
0\le\frac{\alpha}{2}|x_\alpha-y_\alpha|^2
\le
v(x_\alpha)-w(y_\alpha)-\delta|x_\alpha|^2-\max_M(v-w)
\le
b-a-\max_M(v-w).
\]
So \(|x_\alpha-y_\alpha|\to0\). Along any convergent subsequence with \(\alpha_j\to\infty\) the two points share a limit \(z\in\overline B_R(0)\), and semicontinuity gives
\[
\begin{aligned}
\max_M(v-w)
&\le
\limsup_{j\to\infty}\bigl(v(x_{\alpha_j})-w(y_{\alpha_j})-\delta|x_{\alpha_j}|^2\bigr)\\
&\le
v(z)-w(z)-\delta|z|^2
\le
\max_M(v-w)-\delta|z|^2.
\end{aligned}
\]
At the boundary that bound reads \(\max_M(v-w)-\delta R^2<\max_M(v-w)\), so in fact \(z=0\). Compactness then puts every maximizing pair in \(B_{R/2}(0)\times B_{R/2}(0)\) once \(\alpha\) is large enough.

Identify the coordinate chart locally with an open subset of \(\mathbb R^{2n}\). At an interior point \(z\), a vector \(p\in\mathbb R^{2n}\) and a real symmetric \(2n\times2n\) matrix \(X\), the second-order superjets of \(v\) and the second-order subjets of \(w\) are characterized by
\[
(p,X)\in J^{2,+}v(z)
\quad\Longleftrightarrow\quad
v(z+h)\le v(z)+p\cdot h+\tfrac12h^TXh+o(|h|^2),
\]
\[
(p,X)\in J^{2,-}w(z)
\quad\Longleftrightarrow\quad
w(z+h)\ge w(z)+p\cdot h+\tfrac12h^TXh+o(|h|^2),
\]
as \(h\to0\) \cite[Definition~6.8]{GuedjZeriahi17}. Following \cite[(2.6)--(2.7)]{CIL92}, a pair \((p,X)\) belongs to \(\overline{J}^{2,+}v(x_\alpha)\) if and only if points \(x_j\) in the chart and pairs \((p_j,X_j)\in J^{2,+}v(x_j)\) satisfy \((x_j,v(x_j),p_j,X_j)\to(x_\alpha,v(x_\alpha),p,X)\). Likewise, for points \(y_j\) in the chart and pairs \((p_j,Y_j)\in J^{2,-}w(y_j)\), a pair \((p,Y)\) belongs to \(\overline{J}^{2,-}w(y_\alpha)\) if and only if \((y_j,w(y_j),p_j,Y_j)\to(y_\alpha,w(y_\alpha),p,Y)\).
At the interior maximum \((x_\alpha,y_\alpha)\) the theorem of sums \cite[Theorem~3.2]{CIL92} applies with parameter \(1/\alpha\): it produces real symmetric matrices \(X_\alpha,Y_\alpha\) with
\[
\bigl(\alpha(x_\alpha-y_\alpha)+2\delta x_\alpha,X_\alpha\bigr)\in\overline{J}^{2,+}v(x_\alpha),
\quad
\bigl(\alpha(x_\alpha-y_\alpha),Y_\alpha\bigr)\in\overline{J}^{2,-}w(y_\alpha).
\]
The real Hessian of the penalty sends \((\xi,\xi)\) to \((2\delta\xi,0)\), because
\[
\begin{pmatrix}
(\alpha+2\delta)I & -\alpha I\\
-\alpha I & \alpha I
\end{pmatrix}
\begin{pmatrix}\xi\\ \xi\end{pmatrix}
=
\begin{pmatrix}2\delta\xi\\ 0\end{pmatrix}.
\]
Evaluating the upper matrix bound of the theorem at \((\xi,\xi)\) gives
\[
X_\alpha(\xi,\xi)-Y_\alpha(\xi,\xi)
\le
2\delta|\xi|^2+\alpha^{-1}|(2\delta\xi,0)|^2
=
(2\delta+4\delta^2/\alpha)|\xi|^2.
\]
In these coordinates, \(\ddc\varphi(\xi,J\xi)=D^2\varphi(\xi,\xi)+D^2\varphi(J\xi,J\xi)\) and \(\kappa(\xi,J\xi)=4|\xi|^2\). For a \(\kappa\)-unit real vector \(\xi\), apply the bound to \(\xi\) and \(J\xi\); the result is
\[
\begin{aligned}
&Y_\alpha(\xi,\xi)+Y_\alpha(J\xi,J\xi)-X_\alpha(\xi,\xi)-X_\alpha(J\xi,J\xi)\\
&\qquad\ge
-(2\delta+4\delta^2/\alpha)(|\xi|^2+|J\xi|^2)
=
-\delta-2\delta^2/\alpha.
\end{aligned}
\]
Continuity of the operator extends the viscosity inequalities to the closed second-order semijets. For every \(\kappa\)-unit \(\xi\) the subsolution inequality gives
\[
\bigl(\chi(x_\alpha)+e^{-v(x_\alpha)}\omega(x_\alpha)\bigr)(\xi,J\xi)
+X_\alpha(\xi,\xi)+X_\alpha(J\xi,J\xi)\ge0.
\]
At \(y_\alpha\) pick a \(\kappa\)-unit direction \(\xi\) attaining the minimum in the supersolution inequality. Then
\[
\bigl(\chi(y_\alpha)+e^{-w(y_\alpha)}\omega(y_\alpha)\bigr)(\xi,J\xi)
+Y_\alpha(\xi,\xi)+Y_\alpha(J\xi,J\xi)\le0.
\]
The same coordinate vector serves at \(x_\alpha\). Since \(\chi,\omega\) are continuous and \(|x_\alpha-y_\alpha|\to0\),
\[
\|\chi(y_\alpha)-\chi(x_\alpha)\|_\kappa
+e^{-a}\|\omega(y_\alpha)-\omega(x_\alpha)\|_\kappa\to0,
\]
where the norms are operator norms of the coefficient matrices in the fixed chart. For the zeroth-order terms, expand
\[
\begin{aligned}
&e^{-w(y_\alpha)}\omega(y_\alpha)-e^{-v(x_\alpha)}\omega(x_\alpha)\\
&\qquad=
e^{-w(y_\alpha)}\bigl(\omega(y_\alpha)-\omega(x_\alpha)\bigr)
+\bigl(e^{-w(y_\alpha)}-e^{-v(x_\alpha)}\bigr)\omega(x_\alpha).
\end{aligned}
\]
Comparison with \((0,0)\) gave \(v(x_\alpha)-w(y_\alpha)\ge\max_M(v-w)>0\), so
\[
e^{-w(y_\alpha)}-e^{-v(x_\alpha)}
=
\int_{w(y_\alpha)}^{v(x_\alpha)}e^{-t}\,dt
\ge
e^{-b}\bigl(v(x_\alpha)-w(y_\alpha)\bigr)
\ge
e^{-b}\max_M(v-w).
\]
Since \(e^{-w(y_\alpha)}\le e^{-a}\) and \(\omega(x_\alpha)(\xi,J\xi)\ge c_0\), the jet inequalities and the estimates above give
\[
\begin{aligned}
0
&\ge
\bigl(\chi(y_\alpha)+e^{-w(y_\alpha)}\omega(y_\alpha)\bigr)(\xi,J\xi)
+Y_\alpha(\xi,\xi)+Y_\alpha(J\xi,J\xi)\\
&\ge
c_0e^{-b}\max_M(v-w)-\delta-\frac{2\delta^2}{\alpha}
-\|\chi(y_\alpha)-\chi(x_\alpha)\|_\kappa
-e^{-a}\|\omega(y_\alpha)-\omega(x_\alpha)\|_\kappa.
\end{aligned}
\]
Take \(0<\delta<c_0e^{-b}\max_M(v-w)/2\), then \(\alpha\) large. The last lower bound is positive, a contradiction, so \(v\le w\). The same argument works on every fixed bounded range of values.

\emph{Part 2. Perron construction.} Let \(S\) be the family of upper semicontinuous subsolutions with \(a\le v\le b\), and
\[
u(x)=\sup_{v\in S}v(x),\quad x\in M.
\]
The upper and lower semicontinuous envelopes of \(u\) are
\[
u^*(x)=\limsup_{r\downarrow0,\,y\in B_r(x)}u(y),
\quad
u_*(x)=\liminf_{r\downarrow0,\,y\in B_r(x)}u(y).
\]
Since \(a\in S\), and since stability under upper envelopes \cite[Section~4]{CIL92} makes \(u^*\) a subsolution with
\[
a\le u^*\le b,
\quad
u^*\in S,
\]
we have \(u=u^*\).

Suppose that \(u_*\) is not a supersolution; translate the point where it fails to \(0\). Then some \(\varphi\in C^2\) touches \(u_*\) from below at \(0\) with
\[
\varphi(0)=u_*(0),
\quad
\chi+\ddc\varphi+e^{-\varphi}\omega>0\quad\text{at }0.
\]
Since \(\varphi\) touches \(u_*\) from below at \(0\), we have \(\varphi\le u_*\le u\le b\) near \(0\). If \(\varphi(0)=b\), then \(\varphi\) has a local maximum at \(0\) and \(\ddc\varphi(0)\le0\). Hence
\[
\lambda_{\min,\omega}(\chi+\ddc\varphi+e^{-b}\omega)(0)
\le
\lambda_{\min,\omega}(\chi+e^{-b}\omega)(0)<0,
\]
contrary to the strict positivity at the contact point. Thus \(\varphi(0)<b\). Choose \(\varepsilon>0\) so small that at \(0\),
\[
\varphi+\varepsilon<b,
\quad
\chi+\ddc\varphi-\varepsilon\kappa+e^{-\varphi-\varepsilon}\omega>0.
\]
By continuity and the contact from below, take \(R>0\) so that both inequalities and \(\varphi\le u_*\) hold on \(\overline B_R(0)\). Take
\[
0<\delta<\min\{\varepsilon,\varepsilon R^2/4\}.
\]
On \(\overline B_R(0)\) we have \(\varphi+\delta-\varepsilon|z|^2\le\varphi+\varepsilon<b\). Since \(\ddc|z|^2=\kappa\),
\[
\begin{aligned}
&\chi+\ddc(\varphi+\delta-\varepsilon|z|^2)
+e^{-(\varphi+\delta-\varepsilon|z|^2)}\omega\\
&\qquad\ge
\chi+\ddc\varphi-\varepsilon\kappa+e^{-\varphi-\varepsilon}\omega>0.
\end{aligned}
\]
Thus \(\varphi+\delta-\varepsilon|z|^2\) is a strict subsolution. For \(R/2\le|z|\le R\),
\[
\varphi+\delta-\varepsilon|z|^2
\le
\varphi+\delta-\varepsilon R^2/4
<
\varphi
\le
u_*\le u.
\]
The maximum of \(u\) and \(\varphi+\delta-\varepsilon|z|^2\) in \(\overline B_R(0)\) therefore agrees with \(u\) near the boundary and extends by \(u\) outside the ball. A \(C^2\) function touching the maximum from above touches a branch attaining that maximum. Hence the extension is an upper semicontinuous subsolution \cite[Lemmas~4.2 and 4.4]{CIL92}. It is at least \(u\ge a\), and both branches are at most \(b\). Thus it belongs to \(S\).

By the definition of \(u_*(0)\), there are \(x_j\to0\) with \(u(x_j)\to u_*(0)=\varphi(0)\). Thus
\[
\varphi(x_j)+\delta-\varepsilon|x_j|^2-u(x_j)
\to
\varphi(0)+\delta-u_*(0)=\delta>0.
\]
For large \(j\) the extension exceeds \(u(x_j)\) at \(x_j\), contradicting \(u(x_j)=\sup_{v\in S}v(x_j)\). Hence \(u_*\) is a supersolution. Part 1 gives \(u=u^*\le u_*\). Since \(u_*\le u\), we obtain
\[
u=u^*=u_*\in C(M).
\]
Since \(u\) itself belongs to \(S\cap C(M)\), we also have
\[
u(x)=\sup_{v\in S\cap C(M)}v(x),\quad x\in M.
\]

\emph{Part 3. Identification of the top power.}

\emph{Positivity of the current.} Fix a coordinate ball \(B\) and a constant positive definite Hermitian matrix \(Q\). If \(\varphi\in C^2\) touches \(u\) from above at \(x\), the subsolution inequality gives
\[
(\chi+e^{-u}\omega+\ddc\varphi)_x\ge0,
\quad
-\operatorname{tr}\bigl(Q^{-1}(\ddc\varphi)_x\bigr)
\le
\operatorname{tr}\bigl(Q^{-1}(\chi+e^{-u}\omega)_x\bigr).
\]
The operator \(-\operatorname{tr}(Q^{-1}\ddc\,\cdot\,)\) is uniformly elliptic with constant coefficients, and \(\operatorname{tr}(Q^{-1}(\chi+e^{-u}\omega))\) is continuous. By Ishii's theorem \cite[Theorem~1]{Ishii95}, the trace inequality holds in distributions. Since the operator is formally self-adjoint with respect to \(\kappa^n\), for every nonnegative \(\psi\in C_c^\infty(B)\),
\[
\int_B u\,\operatorname{tr}(Q^{-1}\ddc\psi)\,\kappa^n
+
\int_B\psi\,\operatorname{tr}(Q^{-1}(\chi+e^{-u}\omega))\,\kappa^n\ge0.
\]
Take a nonnegative standard mollifier \(\rho_\varepsilon\). On each smaller ball, testing with \(\psi=\rho_\varepsilon(x-\cdot)\) for sufficiently small \(\varepsilon\) gives
\[
\operatorname{tr}\Bigl(Q^{-1}\bigl((\chi+e^{-u}\omega)*\rho_\varepsilon+\ddc(u*\rho_\varepsilon)\bigr)\Bigr)\ge0.
\]
For each \(\xi\in\mathbb C^n\) and \(t>0\), apply this with \(Q^{-1}=\xi\xi^*+tI\). Since
\[
\operatorname{tr}\bigl((\xi\xi^*+tI)H\bigr)=\xi^*H\xi+t\operatorname{tr}H,
\]
letting \(t\downarrow0\) shows that the smoothed form is semipositive. Its first term converges locally uniformly to \(\chi+e^{-u}\omega\) and its second term converges in distributions to \(\ddc u\). Passing to the weak limit gives
\[
\chi+e^{-u}\omega+\ddc u\ge0
\]
as a current. On each smaller ball choose \(C>0\) with \(\chi+e^{-u}\omega\le C\kappa\). Then
\[
\ddc(u+C|z|^2)=\ddc u+C\kappa\ge C\kappa-(\chi+e^{-u}\omega)\ge0.
\]
The local convolutions of \(u+C|z|^2\) are plurisubharmonic and converge locally uniformly to it. Thus \(u+C|z|^2\) is plurisubharmonic, and \(u\) is quasi-plurisubharmonic.

\emph{Vanishing of the top power.} Fix a ball \(B=\{|z|<R\}\) whose closure lies in a chart. Take smooth forms \(\beta_j\to\chi+e^{-u}\omega\) uniformly on \(\overline B\), smooth functions \(\varphi_j\to u|_{\partial B}\) uniformly, and \(\delta_j\downarrow0\) with
\[
-\delta_j\kappa\le\beta_j-(\chi+e^{-u}\omega)\le\delta_j\kappa,
\quad
\|\varphi_j-u\|_{C(\partial B)}\to0.
\]
For \(\varepsilon_j\downarrow0\), Lemma~\ref{lem:Dirichlet} gives
\[
\beta_j+\ddc v_j>0,
\quad
(\beta_j+\ddc v_j)^n=\varepsilon_j\kappa^n,
\quad
v_j|_{\partial B}=\varphi_j.
\]
Since
\[
0<\lambda_{\min,\kappa}(\beta_j+\ddc v_j)\le\varepsilon_j^{1/n},
\]
it remains to prove
\begin{equation}
\label{eq:sandwich}
\begin{aligned}
v_j+\delta_j(|z|^2-R^2)-\|\varphi_j-u\|_{C(\partial B)}&\le u\\
&\le
v_j-\bigl(\delta_j+\varepsilon_j^{1/n}\bigr)(|z|^2-R^2)+\|\varphi_j-u\|_{C(\partial B)}.
\end{aligned}
\end{equation}
For the left inequality,
\[
\begin{aligned}
&(\chi+e^{-u}\omega)+\ddc\bigl(v_j+\delta_j(|z|^2-R^2)-\|\varphi_j-u\|_{C(\partial B)}\bigr)\\
&\qquad\ge\beta_j+\ddc v_j>0,
\end{aligned}
\]
and
\[
\bigl(v_j+\delta_j(|z|^2-R^2)-\|\varphi_j-u\|_{C(\partial B)}\bigr)\big|_{\partial B}\le u.
\]
If the left-hand side of \eqref{eq:sandwich} minus \(u\) attained a positive interior maximum, subtracting that maximum would give a smooth function \(\varphi\) touching \(u\) from below there, with \((\chi+e^{-u}\omega)+\ddc\varphi>0\). This contradicts the supersolution inequality for the equation
\[
\lambda_{\min,\omega}\bigl(\chi+\ddc u+e^{-u}\omega\bigr)=0.
\]
For the right inequality, fix \(\tau>0\). The function
\[
v_j-\bigl(\delta_j+\varepsilon_j^{1/n}+\tau\bigr)(|z|^2-R^2)+\|\varphi_j-u\|_{C(\partial B)}
\]
has boundary value \(\varphi_j+\|\varphi_j-u\|_{C(\partial B)}\ge u\). Adding \(\chi+e^{-u}\omega\) to its complex Hessian gives
\[
\begin{aligned}
&\chi+e^{-u}\omega+\ddc v_j-\bigl(\delta_j+\varepsilon_j^{1/n}+\tau\bigr)\kappa\\
&\qquad\le
\beta_j+\ddc v_j-\bigl(\varepsilon_j^{1/n}+\tau\bigr)\kappa.
\end{aligned}
\]
The minimum eigenvalue of the right-hand side with respect to \(\kappa\) is
\[
\lambda_{\min,\kappa}(\beta_j+\ddc v_j)-\varepsilon_j^{1/n}-\tau\le-\tau.
\]
Hence the minimum eigenvalue of the left-hand side with respect to \(\omega\) is negative. If \(u\) minus the displayed function attained a positive interior maximum, adding that maximum to the function would give upper contact with \(u\), contrary to the subsolution inequality.

Letting \(\tau\downarrow0\) proves \eqref{eq:sandwich}. Consequently
\[
\|v_j-u\|_{C(\overline B)}
\le
\|\varphi_j-u\|_{C(\partial B)}+R^2\bigl(\delta_j+\varepsilon_j^{1/n}\bigr)\to0,
\quad
\ddc v_j\ge-C\kappa.
\]
Lemma~\ref{lem:convergence} makes \((\beta_j+\ddc v_j)^n\) converge weakly to \(\bigl((\chi+e^{-u}\omega)+\ddc u\bigr)^n\) on every smaller ball. Because \((\beta_j+\ddc v_j)^n=\varepsilon_j\kappa^n\), each compactly supported smooth \(\psi\) satisfies
\[
\int_B\psi\,\bigl((\chi+e^{-u}\omega)+\ddc u\bigr)^n
=
\lim_{j\to\infty}\varepsilon_j\int_B\psi\,\kappa^n
=
0.
\]
This is \eqref{eq:min-eigen-solution}. Two continuous viscosity solutions are bounded, so comparison on a bounded range containing both gives uniqueness.
\end{proof}

\subsection{Positivity of the degree}
\label{sec:positivity}
The equation just solved is turned into a lower bound for the volume, and then into positivity of the degree.

\begin{proposition}[A relative lower bound for the conformal volume]
\label{prop:uniform}
Let \((M,\omega,\theta)\) be compact LCK, and let \(u\) be continuous quasi-plurisubharmonic with \(e^{-u}\omega+\Theta+\ddc u\ge0\). Then
\begin{equation}
\label{eq:positive-top}
\int_M(e^{-u}\omega+\Theta+\ddc u)^n
\ge
\int_Me^{-nu}\omega^n>0.
\end{equation}
\end{proposition}

\begin{proof}
The hypothesis says \(\ddc u\ge-(\Theta+e^{-u}\omega)\); the form \(\gamma=\Theta+e^{-u}\omega\) is continuous, and \(u\), being continuous, is locally bounded. Theorem~2 of \cite{Blocki07}, applied to this continuous form \(\gamma\), therefore provides smooth \(u_j\downarrow u\) and \(\varepsilon_j\downarrow0\) with
\[
\Theta+e^{-u}\omega+\ddc u_j\ge-\varepsilon_j\omega.
\]
Dini's theorem makes the convergence \(u_j\to u\) uniform, so for suitable \(\delta_j\downarrow0\),
\[
\begin{aligned}
\Theta+e^{-u_j}\omega+\ddc u_j
&=
\Theta+e^{-u}\omega+\ddc u_j+(e^{-u_j}-e^{-u})\omega\\
&\ge
-\bigl(\varepsilon_j+\|e^{-u_j}-e^{-u}\|_{C(M)}\bigr)\omega\ge-\delta_j\omega.
\end{aligned}
\]
Take \(c>1\). Uniform convergence of \(u_j\to u\) keeps \(\min_M e^{-u_j}\) bounded below by a positive constant, while \(\delta_j\to0\). Hence
\[
c e^{-u_j}\omega+\Theta+\ddc u_j
\ge
\bigl((c-1)e^{-u_j}-\delta_j\bigr)\omega>0
\]
for all sufficiently large \(j\). We apply Theorem~\ref{thm:volume-identity} to the LCK metric \(e^{-u_j}\omega\), whose Lee form is \(\theta-du_j\) and whose weight-bundle curvature is \(\Theta+\ddc u_j\). This gives
\[
\int_M(c e^{-u_j}\omega+\Theta+\ddc u_j)^n
\ge
c^n\int_Me^{-nu_j}\omega^n
\]
for all sufficiently large \(j\). For this fixed \(c\), the forms \(\Theta+ce^{-u_j}\omega\) converge uniformly to \(\Theta+ce^{-u}\omega\), and \(\ddc u_j\) has a common local lower bound. Hence Lemma~\ref{lem:convergence} together with a finite partition of unity gives, for this fixed \(c\),
\[
\int_M(c e^{-u}\omega+\Theta+\ddc u)^n
\ge
c^n\int_Me^{-nu}\omega^n.
\]
By the local expansion \eqref{eq:binomial}, the left-hand side is a polynomial in \(c\). Since \(c>1\) is arbitrary, letting \(c\downarrow1\) yields
\[
\int_M(e^{-u}\omega+\Theta+\ddc u)^n
\ge
\int_Me^{-nu}\omega^n>0.
\]
\end{proof}

\begin{proposition}[Nonnegativity of the degree]
\label{prop:nonneg}
For every Gauduchon metric \(\eta\) on a compact LCK manifold,
\[
 \deg_\eta L\ge0.
\]
\end{proposition}

\begin{proof}
Suppose that \(\int_M\Theta\wedge\eta^{n-1}<0\). Consider the second-order real elliptic operator \(f\mapsto\Lambda_\eta(\ddc f)\). By \eqref{eq:pointwise} and \eqref{eq:Gauduchon-condition},
\begin{equation}
\label{eq:elliptic-kernel}
\int_M\Lambda_\eta(\ddc f)\eta^n
=
n\int_M\ddc f\wedge\eta^{n-1}
=
0.
\end{equation}
For smooth real \(f,g\), integration by parts gives
\[
\int_Mg\,\Lambda_\eta(\ddc f)\,\eta^n
=
n\int_M\ddc f\wedge g\eta^{n-1}
=
n\int_Mf\,\ddc(g\eta^{n-1}),
\]
so that \(((\Lambda_\eta\ddc)^*g)\eta^n=n\,\ddc(g\eta^{n-1})\). Since \(\ddc\eta^{n-1}=0\), both \(\Lambda_\eta\ddc\) and its adjoint annihilate constants; both are real elliptic operators with no zeroth-order term, so the strong maximum principle on the compact connected manifold \(M\) gives
\[
\ker(\Lambda_\eta\ddc)=\ker((\Lambda_\eta\ddc)^*)=\mathbb R.
\]
Now
\[
 \int_M\left(
 \frac{n\int_M\Theta\wedge\eta^{n-1}}{\int_M\eta^n}-\Lambda_\eta\Theta
 \right)\eta^n
 =
 n\int_M\Theta\wedge\eta^{n-1}-n\int_M\Theta\wedge\eta^{n-1}
 =
 0,
\]
so the Fredholm alternative gives a smooth real function \(f\) with
\begin{equation}
\label{eq:Fredholm}
\Lambda_\eta(\Theta+\ddc f)
=
\frac{n\int_M\Theta\wedge\eta^{n-1}}{\int_M\eta^n}.
\end{equation}
Take \(C>0\) with \(e^{-f}\omega\le C\eta\), and at each point take an \(\eta\)-unit vector \(X\) pointing in the direction of the minimum eigenvalue of \(\Theta+\ddc f\). Then
\[
 (\Theta+\ddc f)(X,JX)
 \le
 \frac{\int_M\Theta\wedge\eta^{n-1}}{\int_M\eta^n}<0,
 \quad
 0<e^{-f}\omega(X,JX)\le C,
\]
hence
\begin{equation}
\label{eq:min-eigen-bound}
\lambda_{\min,e^{-f}\omega}\bigl(\Theta+\ddc f\bigr)
\le
\frac{(\Theta+\ddc f)(X,JX)}{e^{-f}\omega(X,JX)}
\le
\frac{\int_M\Theta\wedge\eta^{n-1}}{C\int_M\eta^n}<0.
\end{equation}
Theorem~\ref{thm:min-eigen}, applied with the Hermitian form \(e^{-f}\omega\), now gives a continuous \(u\) for which \(u+f\) is quasi-plurisubharmonic, with
\[
 e^{-(u+f)}\omega+\Theta+\ddc(u+f)\ge0,
\]
and
\[
 \bigl(e^{-(u+f)}\omega+\Theta+\ddc(u+f)\bigr)^n=0.
\]
Since \((e^{-f}\omega,\theta-df)\) is an LCK structure, Proposition~\ref{prop:uniform} gives
\[
 0=\int_M\bigl(e^{-(u+f)}\omega+\Theta+\ddc(u+f)\bigr)^n
 \ge
 \int_Me^{-n(u+f)}\omega^n>0,
\]
a contradiction.
\end{proof}

\begin{proof}[Proof of Theorem~\ref{thm:main}]
Proposition~\ref{prop:nonneg} gives nonnegativity. Assume first that \([\theta]\neq0\), and take \(\omega_g\) as in Lemma~\ref{lem:gauduchon-lee}, so that \(\deg_{\omega_g}L>0\). If \(\deg_\eta L=0\) for some Gauduchon metric \(\eta\), then for every sufficiently small \(t>0\),
\[
 \eta^{n-1}-t\omega_g^{n-1}>0,
 \quad
 \ddc(\eta^{n-1}-t\omega_g^{n-1})=0.
\]
By the same bijection of cones \cite[proof of Theorem~4.7, pp.~279--280, (4.8)--(4.11)]{Michelsohn82}, the form \(\eta^{n-1}-t\omega_g^{n-1}\) equals \(\eta_t^{n-1}\) for a unique positive \(\eta_t\); being \(\ddc\)-closed, this form makes \(\eta_t\) Gauduchon, and
\[
 \deg_{\eta_t}L
 =
 \int_M\Theta\wedge(\eta^{n-1}-t\omega_g^{n-1})
 =
 \deg_\eta L-t\deg_{\omega_g}L=-t\deg_{\omega_g}L<0,
\]
which contradicts Proposition~\ref{prop:nonneg}. Hence every degree is strictly positive. Assume next that \(\theta=dh\). Then \(\Theta=-\ddc h\), and by \eqref{eq:Gauduchon-condition}, for every Gauduchon metric \(\eta\),
\[
 \deg_\eta L
 =
 -\int_M\ddc h\wedge\eta^{n-1}
 =
 -\int_Mh\,\ddc\eta^{n-1}=0.
\]
\end{proof}

\subsection{Pseudoeffectivity of the weight class}
\label{sec:current}
A class in \(H^{1,1}_{BC}(M)\) is pseudoeffective if it is the Bott--Chern class of a positive closed \((1,1)\)-current \cite[Definition~2.17]{Ornea25b}. We apply Theorem~\ref{thm:main} to Conjecture~5.13 of \cite{Ornea25b}.

\begin{corollary}
\label{cor:pseudoeff}
Let \((M,\omega,\theta)\) be a compact LCK manifold. Then \([d^c\theta]_{BC}\) is pseudoeffective. If \([\theta]\neq0\), this class contains a nonzero positive \(d\)-exact \((1,1)\)-current.
\end{corollary}

\begin{proof}
Recall that \(\Theta=d^c\theta=-d\theta^c\). For every Gauduchon metric \(\eta\), Theorem~\ref{thm:main} gives
\[
\int_M\Theta\wedge\eta^{n-1}=\deg_\eta L\ge0.
\]
By Lamari's theorem \cite{Lamari99}, in the Gauduchon formulation of \cite{Ornea25b} (Theorem~2.18), there exists a real distribution \(v\) such that
\[
T=\Theta+\ddc v=d(-\theta^c+d^cv)\ge0.
\]
Thus \(T\) is a positive exact current representing \([d^c\theta]_{BC}\). If \([\theta]\neq0\), then \(\ddc\eta^{n-1}=0\) and Theorem~\ref{thm:main} give
\[
\langle T,\eta^{n-1}\rangle
=
\int_M\Theta\wedge\eta^{n-1}+\langle v,\ddc\eta^{n-1}\rangle
=
\deg_\eta L>0.
\]
Hence \(T\neq0\). If \(\theta=df\), then \(d^c\theta=-\ddc f\) and the Bott--Chern class is zero.
\end{proof}

By Popovici's criterion \cite[Proposition~4.3, p.~531]{Popovici13}, a compact strict LCK manifold admits no strongly Gauduchon metric and hence no balanced metric. This answers Question~47.88 of \cite{OVbook} in the negative.

\section*{Declaration on the use of AI}

GPT 6 Astra was used to help implement the authors' ideas, and we take responsibility for all mathematical arguments and conclusions. Two earlier attempts, based on the volume derivative alone and on the mixed volume identity alone, did not yield a complete proof, since the least eigenvalue of the weight curvature varies and the identity does not reach an arbitrary Gauduchon metric. Inspired by \cite{Yang19} and \cite[Theorem~3.2]{CIL92}, we then solved the minimum-eigenvalue equation on the compact manifold, and AI produced the first draft, including the comparison estimate in Part~1 of Theorem~3.3. We then added the citations already available in the literature (\cite{GuanLi10}, \cite{Blocki07}, \cite{BedfordTaylor82}, \cite{Lamari99}), supplied the missing details and simplified the notation. Finally, AI was used to assist with checking for typos and correcting grammar.

\end{document}